\documentclass[11pt,a4paper]{article}

\usepackage[utf8]{inputenc}
\usepackage[T1]{fontenc}
\usepackage{amsmath,amssymb,amsthm}
\usepackage{geometry}
\usepackage{tikz}
\usepackage{hyperref}

\newtheorem*{maintheorem}{Main Theorem}
\newtheorem*{corA}{Corollary A}
\newtheorem*{corB}{Corollary B}
\newtheorem{lemma}{Lemma}[section]
\theoremstyle{definition}
\newtheorem{definition}{Definition}[section]
\newtheorem{example}{Example}[section]

\title{\textbf{A Weighted GCD-Graph Obstruction to $\mathbb{Z}$-Harmonic Tuples}}
\author{Ofir Schnabel}
\date{}

\begin{document}
	
	\maketitle
	
\begin{abstract}
	We establish a graph-theoretic necessary condition for $\mathbb{Z}$-harmonicity of finite multisets of positive integers. For each prime $p$, we associate a weighted GCD graph to a multiset and show that $\mathbb{Z}$-harmonicity implies the existence of a proper weighted multicoloring using at most $p$ colors. This yields clique inequalities that provide obstructions to $\mathbb{Z}$-harmonicity and, consequently, to the realizability of exact covering systems. We also show that the full multicoloring condition is strictly stronger than the corresponding clique inequalities.
\end{abstract}
	

	
	\section{Introduction}
	For integers $a$ and $m\ge1$, write $a(m)=a+m\mathbb Z$.
	A finite multiset $M=\{m_1,\ldots,m_k\}$ is called
	$\mathbb Z$-harmonic if there exist integers
	$a_1,\ldots,a_k$ such that the progressions
	$a_1(m_1),\ldots,a_k(m_k)$ are pairwise disjoint
	(see~\cite{Huhn1982} and
	\cite[Definition~1.1]{MargolisSchnabel2019}).
	If, in addition,
	$D(M):=\sum_{i=1}^k1/m_i=1$, these progressions
	form an exact covering system (ECS)
	\cite{Erdos1950,PorubskySchonheim2002,Schnabel2015}.
	
	By the generalized Chinese Remainder Theorem,
	$a(m)$ and $b(n)$ are disjoint if and only if
	$\gcd(m,n)\nmid(a-b)$. Hence $\mathbb Z$-harmonicity
	requires $\gcd(m_i,m_j)>1$ for all $i<j$.
	This pairwise condition is far from sufficient,
	even for multisets satisfying $D(M)=1$
	(see \cite{KadoshSchnabel2026}).
	
	To capture simultaneous modular packing constraints across multiple moduli, we associate a weighted graph to each prime divisor. Denote by $\operatorname{supp}(M)$ the set of distinct integers appearing in $M$, and for each $d \in \operatorname{supp}(M)$, let $c_d(M) \ge 1$ denote the multiplicity of $d$ in $M$.
	\begin{definition}[Weighted $p$-GCD Graph]
		Let $M$ be a finite multiset of positive integers and let $p$ be a prime. The \emph{$p$-GCD graph} of $M$, denoted $G_p(M) = (V_p, E_p)$, is the simple undirected graph defined by
		\begin{align*}
			V_p &= \{ d \in \operatorname{supp}(M) : p \mid d \}, \\
			E_p &= \bigl\{ \{d, d'\} \subseteq V_p : d \neq d' \text{ and } \gcd(d, d') = p \bigr\},
		\end{align*}
		equipped with the vertex weight function $w_p : V_p \to \mathbb{Z}_{\ge 1}$ given by
		\[
		w_p(d) = \left\lceil \frac{p \, c_d(M)}{d} \right\rceil.
		\]
	\end{definition}
	Recall that for a graph $G = (V, E)$ and a weight function $w : V \to \mathbb{Z}_{\ge 1}$, a \emph{proper $w$-multicoloring} of $G$ (see \cite{HalldorssonKortsarz2004}) using $C$ colors is an assignment of a subset $\phi(v) \subseteq \{1, \dots, C\}$ of $w(v)$ distinct colors to each vertex $v \in V$ such that $\phi(u) \cap \phi(v) = \emptyset$ whenever $\{u, v\} \in E$. Our main result is the following necessary condition for $\mathbb{Z}$-harmonicity.
	\begin{maintheorem}
		Let $M$ be a finite multiset of positive integers. If $M$ is $\mathbb{Z}$-harmonic, then for every prime $p$, the weighted $p$-GCD graph $G_p(M)$ admits a proper $w_p$-multicoloring using at most $p$ colors.
	\end{maintheorem}
	Since the color sets assigned to vertices of a clique
	are pairwise disjoint, the Main Theorem
	yields the following inequality.
	\begin{corA}[Universal Clique Inequality]
		If $M$ is $\mathbb{Z}$-harmonic, then for every prime $p$ and every clique $K \subseteq V_p$ in $G_p(M)$,
		\begin{equation}\label{eq:clique_weight}
			\sum_{d \in K} \left\lceil \frac{p \, c_d(M)}{d} \right\rceil \le p.
		\end{equation}
	\end{corA}
As an application of Corollary~A, we give a graph-theoretic
proof that the non-realizable candidate multisets constructed
in~\cite[Theorem B]{KadoshSchnabel2026} are not
$\mathbb{Z}$-harmonic.	
	\begin{corB}
		None of the following multisets is $\mathbb{Z}$-harmonic:
		\begin{enumerate}
			\item $M = \bigl\{p^{(p-1)}, (p^2)^{(p-1)}, pq, L^{(c)}\bigr\}$, where $p<q$ are primes, $L=p^3q$ or $L=p^2q^2$, and $c\geq 1$.
			\item $M = \bigl\{(pq)^{((p-1)q+1)}, (pr)^{(b)}, (pqr)^{(c)}\bigr\}$, where $p<q<r$ are primes, $1\leq b\leq p-1$, and $c\geq 1$.
		\end{enumerate}
	\end{corB}
	\section{Proofs}
	We begin with an elementary pigeonhole bound on the number of pairwise disjoint progressions of modulus $d$ that can lie inside a single residue class modulo $p$.
\begin{lemma}\label{lem:packing}
	Let $p\mid d$, where $p$ is prime. At most $d/p$
	distinct progressions of modulus $d$ can lie
	in a fixed residue class modulo $p$.
\end{lemma}
\begin{proof}
	Each residue class modulo $p$ contains exactly
	$d/p$ residue classes modulo $d$.
\end{proof}	
	\begin{proof}[Proof of Main Theorem]
		Suppose that $M$ is $\mathbb{Z}$-harmonic, and let $\mathcal{A} = \{a_i(m_i)\}_{i=1}^k$ be a collection of pairwise disjoint arithmetic progressions realizing $M$. Fix a prime $p$, and identify the set of colors $\{0, 1, \dots, p-1\}$ with the residue classes modulo $p$.
		
		For each vertex $d \in V_p$, let $\mathcal{A}_d \subseteq \mathcal{A}$ denote the subcollection of $c_d(M)$ progressions in $\mathcal{A}$ having modulus $d$. Since $p \mid d$, each progression $a(d) \in \mathcal{A}_d$ is contained in a unique residue class modulo $p$. Define $\phi(d) \subseteq \{0, 1, \dots, p-1\}$ to be the set of residues modulo $p$ occupied by the progressions in $\mathcal{A}_d$:
		\[
		\phi(d) = \{ a \bmod p : a(d) \in \mathcal{A}_d \}.
		\]
		By Lemma~\ref{lem:packing}, each residue class modulo $p$ contains at most $d/p$ progressions from $\mathcal{A}_d$. Therefore, the $c_d(M)$ progressions in $\mathcal{A}_d$ must occupy at least
		\[
		\left\lceil \frac{c_d(M)}{d/p} \right\rceil = \left\lceil \frac{p \, c_d(M)}{d} \right\rceil = w_p(d)
		\]
		distinct residue classes modulo $p$. Choosing any subset $\widetilde{\phi}(d) \subseteq \phi(d)$ of cardinality $|\widetilde{\phi}(d)| = w_p(d)$ assigns the required number of colors from $\{0, 1, \dots, p-1\}$ to each vertex $d \in V_p$.
		
		It remains to verify that $\widetilde{\phi}$ is a proper $w_p$-multicoloring of $G_p(M)$. Let $\{d, d'\} \in E_p$ be an edge, so $\gcd(d, d') = p$. Suppose for contradiction that there exists a color $r_0 \in \widetilde{\phi}(d) \cap \widetilde{\phi}(d') \subseteq \phi(d) \cap \phi(d')$. Then there exist progressions $a(d) \in \mathcal{A}_d$ and $b(d') \in \mathcal{A}_{d'}$ such that
		\[
		a \equiv r_0 \equiv b \pmod p.
		\]
		Since $\gcd(d, d') = p$, it follows that $\gcd(d, d') \mid (a - b)$, so $a(d) \cap b(d') \neq \emptyset$ by the generalized Chinese Remainder Theorem. This contradicts the pairwise disjointness of $\mathcal{A}$. Hence $\widetilde{\phi}(d) \cap \widetilde{\phi}(d') = \emptyset$, and $\widetilde{\phi}$ is a proper $w_p$-multicoloring of $G_p(M)$ using at most $p$ colors.
	\end{proof}
	
	\begin{proof}[Proof of Corollary~B]
		We verify that each multiset violates~\eqref{eq:clique_weight} for the prime $p$:
		\begin{enumerate}
			\item Since $\gcd(p, p^2) = \gcd(p, pq) = \gcd(p^2, pq) = p$, the set $\{p, p^2, pq\}$ induces a clique in $G_p(M)$ with total weight
			\[
			w_p(p) + w_p(p^2) + w_p(pq) = \left\lceil \frac{p(p-1)}{p} \right\rceil + \left\lceil \frac{p(p-1)}{p^2} \right\rceil + \left\lceil \frac{p \cdot 1}{pq} \right\rceil = (p-1) + 1 + 1 = p + 1 > p,
			\]
			contradicting~\eqref{eq:clique_weight}. Thus $M$ is not $\mathbb{Z}$-harmonic.
			\item Since $\gcd(pq, pr) = p$, the vertices $pq$ and $pr$ form an edge in $G_p(M)$ with total weight
			\[
			w_p(pq) + w_p(pr) = \left\lceil \frac{p\bigl((p-1)q + 1\bigr)}{pq} \right\rceil + \left\lceil \frac{p b}{pr} \right\rceil = \left\lceil \frac{(p-1)q + 1}{q} \right\rceil + \left\lceil \frac{b}{r} \right\rceil = p + 1 > p,
			\]
			again violating~\eqref{eq:clique_weight}, so $M$ is not $\mathbb{Z}$-harmonic. \qedhere
		\end{enumerate}
	\end{proof}
	Finally, we demonstrate that the Main Theorem is strictly stronger than Corollary~A.
\begin{example}[A wheel obstruction beyond clique inequalities]
	\label{ex:w5}
		\noindent
				
		\begin{minipage}[c]{0.82\textwidth}
			Consider the six integers
			$
			d_{0}=9, d_{1}=30, d_{2}=231, d_{3}=78, d_{4}=105, d_{5}=429,
			$
			and let $M = \{9, 30, 78, 105, 231, 429\}$. For $p = 3$, every vertex $d_i \in V_3$ has weight $w_3(d_i) = \lceil 3/d_i \rceil = 1$. Moreover, $\gcd(d_i, d_{i+1}) = 3$ (indices modulo $5$), whereas non-consecutive pairs satisfy $\gcd(d_i, d_{i+2}) \in \{6, 15, 21, 33, 39\}$. Consequently, $G_3(M)$ is the $5$-wheel (see picture). Every clique $K$ in $G_3(M)$ has size at most $3$ and satisfies $\sum_{d \in K} w_3(d) \le 3$, and for every other prime $p$ the graph $G_p(M)$ is edgeless. Thus~\eqref{eq:clique_weight} holds for every prime and every clique. However, $G_3(M)$ admits no proper $3$-coloring. By the Main Theorem, $M$ is not $\mathbb{Z}$-harmonic.
		\end{minipage}%
		\hfill
		\begin{minipage}[c]{0.15\textwidth}
			\centering
			\begin{tikzpicture}[
				scale=0.8,
				vtx/.style={circle, draw, fill=black, inner sep=1.4pt},
				lbl/.style={font=\footnotesize}
				]
				\node[vtx] (v0) at (0,0) {};
				\node[lbl, above right=-1.5pt] at (v0) {$9$};
				
				\node[vtx] (v1) at (90:1.15) {};
				\node[lbl, above] at (v1) {$30$};
				
				\node[vtx] (v2) at (18:1.15) {};
				\node[lbl, right] at (v2) {$231$};
				
				\node[vtx] (v3) at (-54:1.15) {};
				\node[lbl, below right=-1pt] at (v3) {$78$};
				
				\node[vtx] (v4) at (-126:1.15) {};
				\node[lbl, below left=-1pt] at (v4) {$105$};
				
				\node[vtx] (v5) at (162:1.15) {};
				\node[lbl, left] at (v5) {$429$};
				
				\foreach \i in {1,...,5} {
					\draw (v0) -- (v\i);
				}
				
				\draw (v1) -- (v2) -- (v3) -- (v4) -- (v5) -- (v1);
			\end{tikzpicture}
		\end{minipage}
	\end{example}
	
	\vspace{1.5em}
	\noindent\textsc{Department of Mathematics, ORT Braude College, 2161002 Karmiel, Israel}\\
	\emph{Email address:} \texttt{ofirsch@braude.ac.il}
\end{document}